\documentclass{article}
\usepackage{graphicx} 

\usepackage{amsmath,amsthm,amsfonts,color,upgreek}
\usepackage{amssymb}
\usepackage{graphicx}
\usepackage{setspace}
\usepackage{mathrsfs}
\usepackage{graphicx}
\usepackage[shortlabels]{enumitem}
\usepackage{authblk}
\usepackage{verbatim}
\usepackage{chngcntr}
\numberwithin{equation}{section}

\usepackage{amsmath, amssymb, amsthm,thmtools}
\usepackage{mathrsfs}

\newtheorem{theorem}{Theorem}[section]
\newtheorem{lemma}[theorem]{Lemma}
\newtheorem{corollary}[theorem]{Corollary}
\newtheorem{remark}[theorem]{Remark}
\newtheorem{proposition}[theorem]{Proposition}

\newtheorem{conjecture}[theorem]{Conjecture}

\newtheorem{claim}{Claim}

\usepackage{setspace}
\usepackage{geometry}
\newcommand{\C}{\mathcal{C}}

\newcommand{\F}{\mathcal{F}}
\newcommand{\G}{\mathcal{G}}
\newcommand{\cH}{\mathcal{H}}

\title{Maximum number of minimal covers of a family}
\author{Yandong Bai
\thanks{School of Mathematics and Statistics,
Xi'an--Budapest Joint Research Center for Combinatorics,
Northwestern Polytechnical University, Xi'an 710129, China.
E-mail: {\tt bai@nwpu.edu.cn}.}
\quad Haoyun Gu
\thanks{School of Mathematics and Statistics,
Northwestern Polytechnical University, Xi'an 710129, China.
E-mail: {\tt haoyungu@mail.nwpu.edu.cn}.}
\quad Balázs Patkós
\thanks{Alfr\'ed R\'enyi Institute of Mathematics \& Department of Computer Science and Information Theory, Budapest University of Technology and Economics. E-mail: {\tt patkos@renyi.hu}.}
\quad Wenston J.T. Zang
\thanks{School of Mathematics and Statistics,
Xi'an--Budapest Joint Research Center for Combinatorics,
Northwestern Polytechnical University, Xi'an 710129, China.
E-mail: {\tt zang@nwpu.edu.cn}.}
}
\date{}

\begin{document}

\maketitle

\begin{abstract}
    The covering number and the number of minimal covers play an important role in intersection problems of set families. A set $C$ is a $(p,i)$-cover of a family $\F$ if $|C|=p+i$ and $|F\cap C|\ge p$ for all $F\in \F$, and it is called \textit{minimal} if for any proper subset $C'$ of $C$ there exists $F\in \F$ with $|C'\cap F|<p$. In this paper, we introduce and address the following two quantities. For a family $\F$, let $\phi(\F,p,i)$ be number of minimal $(p,i)$-covers of $\F$. Define $\phi(k,p,i):=\max\{ \phi(\F,p,i): \F ~\text{is $k$-uniform} \}$ and  $\phi_{i+1}(k,p,i):=\max\{ \phi(\F,p,i): \F ~\text{is $k$-uniform}, ~\tau(\F)=i+1 \}.$ By an old observation of Gy\'arf\'as $\phi(k,1,i)=\phi_{i+1}(k,1,i)=k^{i+1}$. We determine the following values of these functions:
    \begin{itemize}
        \item 
        $\phi(k,p,1)=\phi_{2}(k,p,1)=\binom{k+1}{p+1}$ for all $k\ge p\ge 2$,
        \item 
        $\liminf_{k}\frac{\phi(k,p,i)}{\phi_{i+1}(k,p,i)}>1$ for every fixed $p,i\ge 2$,
        \item 
        $\phi(k,2,2)=\binom{k}{2}^2$.
    \end{itemize}
    We also establish a connection between $\phi_{i+1}(k,p,i)$ and the maximum sum $m(n,\ell,k,p,i+1)$ of sizes of a pair of cross-$p$-intersecting families $\F\subseteq \binom{[n]}{\ell},\G\subseteq \binom{[n]}{k}$ if $\ell$ is large enough compared to $k$ and $\G$ has covering number $i+1$. Our results allow us to determine $m(n,\ell,k,p,2)$.
\end{abstract}
\section{Introduction}

We use standard notation: $[n]$ denotes the set of the first $n$ positive integers, and for a set $X$, we write $2^X$ and $\binom{X}{k}$ to denote its power set and the set of its $k$-element subsets, respectively.

\medskip

A set $C$ is said to be a \textit{cover} or a \textit{transversal} of a set family $\F$ if $C\cap F$ is non-empty for all $F\in \F$. A set $C$ is a \textit{minimal cover} of $\F$ if it is a cover and no proper subset $C'$ of $C$ is a cover of $\F$. The \textit{covering number} $\tau(\F)$ is the minimum size of a cover of $\F$. This notion and this parameter play an important role in intersection theorems and in general in extremal set theory and extremal hypergraph theory. Stability results for intersecting families \cite{ErdosKoRado1961} are often expressed via the covering number \cite{FOT1995,FOT1996,FOT98,FW25,FWfive,HiltonMilner1967,K26}. If $C$ is a cover of an intersecting family $\F$, then any set $G\supset C$ can be added to $\F$ while preserving its intersecting property. So counting the number of covers provides bounds on the size of the family.

The starting point of our investigations is an old result of Gy\'arf\'as \cite{Gy} (see also \cite{Tuza1994}) that states that the maximum number of minimal covers of size $s$ of a $k$-uniform family $\F$ is $k^s$ and so is independent of how large the ground set $\cup_{F\in \F}F$ can be.
Let us continue with the main definitions of the paper. A \textit{$(p,i)$-cover} $T$ of $\F\subset 2^{[n]}$ is a $(p+i)$-set with $|T\cap F|\ge p$ for all $F\in \F$, and it is called \textit{minimal} if for any proper subset $T'$ of $T$ there exists $F\in \F$ with $|T'\cap F|<p$. 
Let $\C_{p,i}(\F)$ denote the set of minimal $(p,i)$-covers of $\F$ and write $\phi(\F,p,i)=|\C_{p,i}(\F)|$. Define
\[
    \phi(k,p,i):=\max\{ \phi(\F,p,i): \F ~\text{is $k$-uniform} \}, \quad \phi_{i+1}(k,p,i):=\max\{ \phi(\F,p,i): \F ~\text{is $k$-uniform}, ~\tau(\F)=i+1 \}.
\]
With this notation, the above result by Gy\'arf\'as states that $\phi(k,1,i)=k^{i+1}$. Observe that for $\F$ to have a minimal $(p,i)$-cover, $\tau(\F)\le i+1$ must hold. Indeed, if $C$ is a minimal $(p,i)$-cover of $\F$ with $\tau(\F)\ge i+2$, then for  $C'\subset C$ with $|C'|=i+1$, there would exist $F\in \F$ with $C'\cap F=\emptyset$, but then $|C\cap F|\le p-1$ would contradict that $C$ is a $(p,i)$-cover. This argument also shows that if $\F$ has covering number $i+1$, then every $(p,i)$-cover is a minimal $(p,i)$-cover. 

One could also define $\phi_j(k,p,i)$ as $\max\{\phi(\F,p,i): \F ~\text{is $k$-uniform}, ~\tau(\F)\ge j\}$ and we would have $\phi(k,p,i)=\phi_1(k,p,i)\ge\phi_2(k,p,i)\ge \dots \ge \phi_{i+1}(k,p,i)$. We will only focus on $\phi(k,p,i)$ and $\phi_{i+1}(k,p,i)$ as the former is the most natural function, while the latter has some implications to cross-intersection problems as we will point out below.

Let us quickly prove that the functions $\phi$ and $\phi_{i+1}$ are well-defined and they do not depend on the size of the underlying set of the families. The next proposition has the Gy\'arf\'as result as its special case $p=1$.

\begin{proposition}\label{trivialbound}
    For any $k\ge p$, the bounds $\phi(k,p,i)\le \binom{k}{p}k^i$ and $\phi_{i+1}(k,p,i)\le \frac{k^i}{p^i}\binom{k}{p}$ hold.
\end{proposition}

\begin{proof}
For a $k$-uniform family $\F$, fix $F\in \F$ and for non-cover set $S$ of $\F$ let $F_S\in \F$ be a set with $S\cap F_S=\emptyset$ and for a non-$p$-cover set $S$ of $\F$ let $G_S\in \F$ be a set with $|S\cap G_S|<p$. For a sequence $x_1,x_2,\dots$ of elements, write $X_j=\{x_1,x_2,\dots,x_j\}$.

For the upper bound on $\phi(k,p,i)$ consider ordered $(p+i)$-tuples $(x_1,x_2\dots,x_{p+i})$ of distinct elements such that $x_1,x_2,\dots,x_p\in F$, and for every $j$ with $p\le j \le p+i-1$ we have $x_{j+1}\in G_{X_j}$. The number of such $(p+i)$-tuples is at most $k(k-1)\ldots (k-p+1)k^{i}$. For every $C\in \C_{p,i}(\F)$, we have $|C\cap F|\ge p$ and, by minimality of $C$, no proper subset $S\subsetneq C$ is a $p$-cover and so $G_S$ exists. Therefore $C$ can be ordered in at least $p!$ ways to satisfy the properties needed. Consequently, $|\C_{p,i}(\F)|\le \frac{1}{p!}k(k-1)\ldots (k-p+1)k^{i}=\binom{k}{p}k^i$.

Similarly, for the upper bound on $\phi_{i+1}(k,p,i)$, consider ordered $(p+i)$-tuples $(x_1,x_2\dots,x_{p+i})$ of distinct elements such that $x_1\in F$,  for every j with $1\le  j<i$, we have $x_{j+1}\in F_{X_j}$ and $x_{i+1},x_{i+2},\dots,x_{i+p}\in F_{X_i}$ (as $\tau(\F)=i+1$, the set $F_{X_i}$ exists). The number of such tuples is $k^{i}k(k-1)\ldots (k-p+1)$. For every $C\in \C_{p,i}(\F)$, we have $|C\cap F|\ge p$ and, for every subset $S$ of size at most $i$, we have $|C\cap F_S|\ge p$. Therefore when ordering $C$ to satisfy the properties needed, we can pick the first $i$ elements in $p$ ways each and the last $p$ elements in $p!$ ways. Consequently, $|\C_{p,i}(\F)|\le \frac{1}{p^{i}}\frac{1}{p!}k(k-1)\ldots (k-p+1)k^{i}=\binom{k}{p}\frac{k^i}{p^i}$.
\end{proof}

Let us now state our results concerning values of $\phi(k,p,i)$ and $\phi_{i+1}(k,p,i)$. We first consider the case $i=1$.

\begin{restatable}{theorem}{mainthm}\label{thm:main}
    For $2\le p\le k$, 
    $\phi(k,p,1)=\phi_2(k,p,1)=\binom{k+1}{p+1}$.
    Moreover, if $\F$ is a $k$-uniform family with $\tau(\F)=2$, then
    \[
    \phi(\F,p,1)=\binom{k+1}{p+1}
    \]
    if and only if $\F=\binom{X}{k}$ for some $(k+1)$-set $X$.
 \end{restatable}

\begin{remark}
The assumption $\tau(\F)=2$ in the uniqueness statement cannot be omitted. Indeed, let $Y$ be a $(k+1)$-set, fix $a\in Y$, and put
\(
\F=\binom{Y}{k}\setminus\{Y\setminus\{a\}\}.
\)
Then $\bigcap_{F\in\F}F=\{a\}$, so $\tau(\F)=1$. Nevertheless, for every $2\le p<k$, the minimal $(p,1)$-covers of $\F$ are exactly the members of $\binom{Y}{p+1}$. Indeed, every $(p+1)$-subset of $Y$ meets every member of $\F$ in at least $p$ points, while each of its $p$-subsets contains a point $x\in Y\setminus\{a\}$ and therefore meets $Y\setminus\{x\}\in\F$ in only $p-1$ points. On the other hand, a $(p+1)$-set not contained in $Y$ contains at most $p$ points of $Y$ and fails to be a $p$-cover after choosing a member of $\F$ that omits one of its points in $Y\setminus\{a\}$. Thus
$\phi(\F,p,1)=\binom{k+1}{p+1}$,
although $\F$ is not of the form $\binom{X}{k}$.
\end{remark}

Gy\'arfas's result and the construction of $i+1$ pairwise disjoint $k$-sets show that $\phi(k,1,i)=\phi_{i+1}(k,1,i)$. Our next theorem states that the two parameters differ for all sufficiently large $k$ when $p,i\ge 2$.

\begin{theorem}\label{comparison}
    For any $p,i\ge 2$, we have $\liminf_{k}\frac{\phi(k,p,i)}{\phi_{i+1}(k,p,i)}>1$.
\end{theorem}

Finally, we determine $\phi(k,p,i)$ for the smallest possible values $p,i\ge 2$.

\begin{restatable}{theorem}{thmktwotwo}\label{thm:k22}
  For every positive integer $k$, $\phi(k,2,2)=\binom{k}{2}^{\!2}$.
\end{restatable}

Now we turn to the motivation of the function $\phi_{i+1}(k,p,i)$. A pair $\F,\G$ of families are cross-$p$-intersecting  if $|F\cap G|\ge p$ holds for all $F\in \F,G\in\G$. Extremal problems for cross-\(p\)-intersecting families have been studied extensively, with both the sum and the product of the family sizes serving as natural objective functions; see, for example, \(\cite{FT,BorgSumProduct,BorgUniformProduct,BorgWeights,Frankl2024}\). Recent developments include sharp product bounds for cross-\(p\)-intersecting uniform families \(\cite{ZhangWu,BaoJi}\) and product versions of the Hilton–Milner theorem under non-triviality assumptions \cite{FranklWangProductII}. We focus on the sum of the family sizes. It follows from the Kruskal-Katona shadow theorem \cite{Katona1968, Kruskal1963} that if $\F\subset \binom{[n]}{\ell}, \G\subset \binom{[n]}{k}$ and $k\le \ell$ and $\F,\G$ are cross-$p$-intersecting with $n\ge k+\ell $, then $|\F|+|\G|$ is maximized with $\F=\binom{[n]}{\ell},\G=\emptyset$. There are several ways how one can exclude this degenerate extremal case. One such possibility is to prescribe $\tau(\G)$ to be large.
Let $m(n,\ell,k,p,q)$ be the maximum of $|\mathcal{F}|+|\mathcal{G}|$ over all cross-$p$-intersecting pairs $\mathcal{F}\subseteq \binom{[n]}{\ell},\mathcal{G}\subseteq \binom{[n]}{k}$ with $\tau(\mathcal{G})\ge q$. Let us mention that Bai and Gu \cite{BaiGu2026} considered a similar problem: maximizing the sum of the sizes of cross-1-intersecting families $\mathcal{F}\subseteq \binom{[n]}{\ell},\mathcal{G}\subseteq \binom{[n]}{k}$ with constraints both on $\tau(\F)$ and $\tau(\mathcal{G})$.

Our last theorem connects the problem of determining $m(n,\ell,k,p,q)$ and that of determining $\phi_{i+1}(k,p,i)$. For any family $\mathcal{G}$, we define $\mathcal{F}_{\mathcal{G},n,\ell,p}=\{F\in \binom{[n]}{\ell}: |F\cap G|\ge p, \, G\in \mathcal{G}\}$. 

\begin{restatable}{theorem}{crosspintersecting}\label{crosspintersecting}
    Let $k,p,q$ be fixed positive integers with $p\le k$. Suppose $k+p+q\le \ell$ and $n$ is large enough. Then for $n$ tending to infinity and $\ell$ fixed, we have \[m(n,\ell,k,p,q)=(\phi_{q}(k,p,q-1)+o(1))\binom{n-p-q+1}{\ell-p-q+1}.\] Moreover, if there exists a unique (up to isomorphism) $k$-uniform family $\mathcal{G}$ with $\tau(\G)=q$ whose number of minimal $(p,q-1)$-covers is $\phi_{q}(k,p,q-1)$, then $m(n,\ell,k,p,q)= |\mathcal{F}_{\mathcal{G},n,\ell,p}|+|\mathcal{G}|$. 
\end{restatable}

Theorem \ref{thm:main} and Theorem \ref{crosspintersecting} imply the following result.

\begin{corollary} \label{c-p inter}
    Let $\F\subseteq \binom{[n]}{\ell},\G\subseteq \binom{[n]}{k}$ be cross-$p$-intersecting families with $\tau(\G)\ge 2$ and $2\le p\le k, ~k+p+2\le \ell$. If $n$ is large enough, then $|\F|+|\G|\le |\F_{\binom{[k+1]}{k},n,\ell,p}|+k+1$ and equality holds if and only if $\G=\binom{X}{k}$ for some $(k+1)$-set $X$ and $\F=\F_{\binom{X}{k},n,\ell,p}$.
\end{corollary}

When $k > p+1$ and $k > \ell$, Corollary \ref{c-p inter} provides a generalization of a result established by Frankl in \cite{Frankl2024}.

The remainder of the paper is organised as follows: in Section 2, we describe several constructions giving lower bounds on $\phi(k,p,i)$ and $\phi_{i+1}(k,p,i)$. These constructions and Proposition \ref{trivialbound} will imply Theorem \ref{comparison}. Then Sections 3, 4, and 5 contain the proofs of Theorem \ref{thm:main}, Theorem \ref{thm:k22}, and Theorem \ref{crosspintersecting}.

\section{Constructions}

In this section, we describe families that are possible candidates to achieve the values $\phi(k,p,i)$ or $\phi_{i+1}(k,p,i)$ for some $p$ and $i$. We start with the case  with the covering number constraint. The first example is the complete $k$-uniform hypergraph on $k+i$ vertices $\F^i_k:=\binom{[k+i]}{k}$. By the pigeonhole principle, $\tau(\F^i_k)=i+1$ and the family of minimal $(p,i)$-covers of $\F^i_k$ is $\binom{[k+i]}{p+i}$. This shows $\phi_{i+1}(k,p,i)\ge \binom{k+i}{p+i}$ for all $p<k$ and $i$. 

Next we show that $\F^i_k$ is a special case of a more general family. For any $p\le h \le k$, we define the family $\F^i_{h,k}$ as follows: let $V_1,V_2,\dots,V_{h+i},R$ be pairwise disjoint sets with $|V_1|= |V_2|=\dots=|V_{h+i}|=\lfloor \frac{k}{h}\rfloor$ and $|R|=(k-h\lfloor \frac{k}{h}\rfloor)\binom{h+i}{h}$. Partition $R$ into $\cup_{A\in \binom{[h+i]}{h}}R_A$ with $|R_A|=k-h\lfloor \frac{k}{h}\rfloor$ for all $A$. Then define
\[
\F^i_{h,k}:=\left\{R_A\cup \bigcup_{j\in A}V_j: A\in \binom{[h+i]}{h}\right\}.
\]

Observe that $\F^i_k=\F^i_{k,k}$ and Theorem \ref{thm:main} claims that $\F^1_k$ is the family giving $\phi_{2}(k,p,1)$. Also, in the case $p=h=1$, $\F^i_{1,k}$ consists of $i+1$ pairwise disjoint sets and Gy\'arf\'as's result shows that $\F^i_{1,k}$ attains the value of $\phi_{i+1}(k,1,i)$.

We claim $\tau(\mathcal F^i_{h,k})=i+1$. Any partial transversal of the $V_j$s of size $i+1$ is a cover showing $\tau(\F^i_{h,k})\le i+1$. If $|C|\le i$, then $|[h+i]\setminus C|\ge h$ and as $\binom{h}{|[h+i]\setminus C|}\ge |[h+i]\setminus C|$, there exists $A\in \binom{[h+i]}{h}$ with $C\cap (R_A\cup \bigcup_{j\in A}V_j)=\emptyset$. This establishes $\tau(\F^i_{h,k})=i+1$.
Furthermore, $|\mathcal C_{p,i}(\mathcal F^i_{h,k})|
\ge
\binom{h+i}{p+i}\left\lfloor\frac kh\right\rfloor^{p+i}$ as partial transversals of the $V_j$s of size $p+i$ are minimal $(p,i)$-covers.

We propose the following general conjecture.

\begin{conjecture}\label{restrictedconjecture}
For $2\le p<k$, 
\[
   \phi_{i+1}(k,p,i)=(1+o(1))\max_{p\le h\le k}|\C_{p,i}(\F^i_{h,k})|=(1+o(1))\max_{p\le h\le k} \binom{h+i}{p+i}\left(\frac{k}{h}\right)^{p+i}.
\]
\end{conjecture}

\bigskip

We continue with constructions for the non-restricted case. If $p=i$, then for the family $\F_{k,pair}$ consisting of two disjoint $k$-sets, we have $\phi(\F_{k,pair},p,p)=\binom{k}{p}^2$ and Theorem \ref{thm:k22} shows that this construction is extremal for $p=2=i$.

If $i<p$, then one can consider $\F_{k,pair,m}$ consisting of a pair $F_1,F_2$ of $k$-sets intersecting in $m$ elements. Then a minimal $(p,i)$-cover of $\F_{k,pair,m}$ has to contain $p-i$ elements of $F_1\cap F_2$ and $i$ elements from $F_1\setminus F_2$ and $F_2 \setminus F_1$ each. Thus $|\C_{p,i}(\F_{k,pair,m})|=\binom{m}{p-i}\binom{k-m}{i}^2$.

Finally, we introduce the general sunflower construction. Let $d$ be a positive divisor of $i$ for which
$\frac id\le p$.
Take pairwise disjoint sets $Q,P_1,\dots,P_{d+1}$
with $|Q|=q, |P_j|=k-q$,
and define $F_j=Q\cup P_j, 1\le j\le d+1$.
Thus $\F=\{F_1,\dots,F_{d+1}\}$ is a $k$-uniform sunflower with core
$Q$.

\begin{proposition}\label{prop:exact-sunflower-count}
The minimal $(p,i)$-covers of the family $\F$ are precisely the sets containing
$p-\frac id$ points of $Q$ and
$\frac id$
points of each petal $P_j$.  Consequently,
\[
 \phi(\F,p,i)
 =
 \binom q{p-i/d}
 \binom{k-q}{i/d}^{d+1}.
\]
\end{proposition}

\begin{proof}
Every set with the asserted distribution meets each $F_j$ in
exactly $p-\frac{i}{d}+\frac{i}{d}=p$
points.  Deleting a core point makes every intersection smaller
than $p$, while deleting a point of $P_j$ makes the intersection
with $F_j$ smaller than $p$.  Hence every such cover is minimal.

Conversely, let $T$ be a minimal $(p,i)$-cover, and write $z=|T\cap Q|, x_j=|T\cap P_j|$.
No point outside $Q\cup P_1\cup\cdots\cup P_{d+1}$ can belong to a
minimal cover.  Moreover, every $x_j$ must be positive.  Indeed, if
$x_j=0$, then $z\ge p$; in that case no selected petal point can be
essential, and a set of size greater than $p$ cannot be minimal.

Since $x_j>0$, minimality at a point of $T\cap P_j$ gives $z+x_j=p$.
Thus all $x_j$ have a common value $p-z$.  The size condition is
$z+(d+1)(p-z)=p+i$.
This simplifies to $d(p-z)=i$.  Therefore, $x_j=p-z$ yields $x_j=\frac id,
 z=p-\frac id$,
as claimed.
\end{proof}

Based on the constructions above, we are ready to prove Theorem \ref{comparison}.

\begin{proof}[Proof of Theorem \ref{comparison}]
    We will always compare the number of $(p,i)$-covers of one of the above constructions to the upper bound $\phi_{i+1}(k,p,i)\le \frac{k^i}{p^i}\binom{k}{p}$ of Proposition \ref{trivialbound}. We consider three cases according to the relationship of $p$ and $i$.

    \medskip

    \textsc{Case I} $i=p$.

    \smallskip

    By the construction $\F_{k,pair}$, we have $\phi(k,p,p)\ge \binom{k}{p}^2$, and so $\frac{\phi(k,p,p)}{\phi_{p+1}(k,p,p)}\ge \frac{p^p\binom{k}{p}}{k^p}\ge \frac{p^p}{p!}-o(1)>1$.

    \smallskip

    \textsc{Case II} $i<p$.

    \smallskip

    By construction $\F_{k,pair,m}$ we have $\phi(k,p,i)\ge \binom{m}{p-i}\binom{k-m}{i}^2$. Choosing $m=\lfloor \frac{p-i}{p+i}k\rfloor$, we obtain $\phi(k,p,i)\ge  [\frac1{(p-i)!(i!)^2}
 \left(\frac{p-i}{p+i}\right)^{p-i}
 \left(\frac{2i}{p+i}\right)^{2i}+o(1)]k^{p+i}$. So
 \[
 \frac{\phi(k,p,i)}{\phi_{i+1}(k,p,i)}\ge  p^ip!\frac1{(p-i)!(i!)^2}
 \left(\frac{p-i}{p+i}\right)^{p-i}
 \left(\frac{2i}{p+i}\right)^{2i}+o(1).
 \]
Writing $U_{p,i}= p^ip!\frac1{(p-i)!(i!)^2}
 \left(\frac{p-i}{p+i}\right)^{p-i}
 \left(\frac{2i}{p+i}\right)^{2i}$, for $2\le i \le p-2$ we obtain
 \[
 \frac{U_{p,i+1}}{U_{p,i}}
 ={}\frac{4p}{p+i+1}
 \left(1-\frac1{p-i}\right)^{p-i-1}
 \left(1+\frac1i\right)^{2i}
 \left(1-\frac1{p+i+1}\right)^{p+i}.
\]
Using
\[
 \frac{4p}{p+i+1}>2,
 \quad
 \left(1-\frac1{p-i}\right)^{p-i-1}>e^{-1},
 \quad\left(1+\frac1i\right)^{2i}\ge\frac{81}{16},
 \quad
 \left(1-\frac1{p+i+1}\right)^{p+i}>e^{-1},
\]
we obtain
\[
 \frac{U_{p,i+1}}{U_{p,i}}
 >\frac{81}{8e^2}>1.
\]
Thus it is enough to consider $i=2$, where
\[
 U_{p,2}
 =\frac{64p^3(p-1)(p-2)^{p-2}}{(p+2)^{p+2}}
 \qquad(p\ge3).
\]
For $p=3,4,5,6$, the values are respectively
\[
 \frac{3456}{3125},\qquad
 \frac{256}{243},\qquad
 \frac{864000}{823543},\qquad
 \frac{135}{128}.
\]
For $p\ge6$, the expression $\frac{64p^3(p-1)(p-2)^{p-2}}{(p+2)^{p+2}}$ is increasing so $U_{p,2}>1$ as claimed. Too see this, consider the derivative of the logarithm of the function $f(p)=\frac{64p^3(p-1)(p-2)^{p-2}}{(p+2)^{p+2}}$:
we have $(\log f)'(p)
=\frac3p+\frac1{p-1}-\log\frac{p+2}{p-2}$.
Using
\[
\log\frac{p+2}{p-2}
\le \frac4p+\frac{16}{3p(p^2-4)},
\]
gives
\[
(\log f)'(p)\ge
\frac1{p(p-1)}-\frac{16}{3p(p^2-4)}>0
\qquad(p\ge6).
\]

    \smallskip

    \textsc{Case III} $i>p$.

    \smallskip

    In this case, we consider the sunflower construction with $i=d$ and $q=\lfloor \frac{p-1}{p+i}k\rfloor$. By Proposition \ref{prop:exact-sunflower-count}, $\phi(k,p,i)\ge \binom{q}{p-1}(k-q)^{i+1}=[\frac{(p-1)^{p-1}(i+1)^{i+1}}{(p-1)!(p+i)^{p+i}}+o(1)]k^{p+i}$. Therefore, using Proposition \ref{trivialbound},
    \[
    \frac{\phi(k,p,i)}{\phi_{i+1}(k,p,i)}\ge p^{i+1}\left(\frac{p-1}{p+i}\right)^{p-1}\left(\frac{i+1}{p+i}\right)^{i+1}+o(1)
    \]
    Writing $V_{p,i}=p^{i+1}\left(\frac{p-1}{p+i}\right)^{p-1}\left(\frac{i+1}{p+i}\right)^{i+1}$, we see $\frac{\partial}{\partial i}\log V_{p,i}=\log \frac{p(i+1)}{p+i}>0$. It therefore suffices to consider $i=p+1$.  Directly,
\[
 V_{2,3}=\frac{4096}{3125}>1,
 \qquad
 V_{3,4}=\frac{3037500}{823543}>1.
\]
For $p\ge4$,
\[
 V_{p,p+1}
 >\left(\frac27\right)^{p-1}
   \left(\frac p2\right)^{p+2}
 =\frac{p^{p+2}}{8\cdot7^{p-1}}>1.
\]
\end{proof}

\section{The case $i=1$}

In this section, we prove Theorem \ref{thm:main}. We first reduce the problem to the case $p=2$ and in general show that if $|\C_{i+1,i}(\F^i_k)|=\phi_{i+1}(k,i+1,i)$, then $|\C_{p,i}(\F^i_k)|=\phi_{i+1}(k,p,i)$ for all $p\ge i+1$, i.e. Conjecture \ref{restrictedconjecture} in the case $p>i$ would follow from the case $p=i+1$.

We will need the following definition and classical result. For a family $\F$, its \textit{$\ell$-shadow} $\partial_\ell(\F)$ is $\{G:|G|=\ell ~\exists F\in \F, ~G \subseteq F\}$.
The celebrated shadow theorem of Kruskal and Katona \cite{Kruskal1963, Katona1968} determines the minimum size of the $\ell$-shadow of a $k$-uniform family of fixed size. We will need the relaxed dual form of the theorem due to Lov\'asz.

\begin{lemma}[Lov\'asz \cite{LovaszCombinatorialProblems}]\label{lem:clique-KK}
Let $\mathcal H$ be an $r$-uniform family and let $x\ge r+1$ be real.
If $|\mathcal H|\le\binom xr$,
then the number of $(r+1)$-sets all of whose $r$-subsets belong to
$\mathcal H$ is at most $\binom{x}{r+1}$. Furthermore, equality holds if and only if $x$ is an integer and $\mathcal H=\binom{X}{r}$ for some $x$-set $X$.
\end{lemma}

\begin{lemma}\label{reduction_restricted}
    Suppose that $\phi_{i+1}(k,i+1,i)
 \le\binom{k+i}{2i+1}$.
Then for every $p$ with $i+1\le p\le k$,
$\phi_{i+1}(k,p,i)
 \le\binom{k+i}{p+i}$.
\end{lemma}

\begin{proof} The proof relies on the following claim.
    
\begin{claim}\label{claim:one-step}
Let $\F$ be $k$-uniform with $\tau(\F)=i+1$.  If
 $|\C_{p-1,i}(\F)|
 \le\binom{k+i}{p+i-1}$,
then $|\C_{p,i}(\F)|
 \le\binom{k+i}{p+i}$.
\end{claim}

\begin{proof}[Proof of Claim]
If $T\in\C_{p,i}(\F)$ and $U\in\binom{T}{p+i-1}$, then for every
$F\in\F$, $|U\cap F|\ge |T\cap F|-1\ge p-1$. So $U$ is a $(p-1)$-cover of $\F$ and minimality follows from $\tau(\F)=i+1$ as for any $i$-set $I$ there is $F_I\in \F$ with $F_I\cap I=\emptyset$ and thus for any $I \subset U'\subset U$ with $|U'|=p+i-2$, we have $|F_I\cap U'|\le p-2$.
Thus $\partial_{p+i-1}\C_{p,i}(\F)
 \subseteq\C_{p-1,i}(\F)$.
Equivalently, $\C_{p,i}(\F)$ is contained in the family of
$(p+i)$-cliques of the $(p+i-1)$-uniform family
$\C_{p-1,i}(\F)$.  Apply Lemma~\ref{lem:clique-KK} with
$r=p+i-1,
 ~x=k+i$.
\end{proof}

Applying Claim~\ref{claim:one-step}
repeatedly to a family $\F$ with $|\C_{p,i}(\F)|=\phi_{i+1}(k,p,i)$, we obtain the lemma.
\end{proof}

Let us mention that the same argument yields that an asymptotic result on $\phi_{i+1}(k,i+1,i)$ would imply an asymptotic result on $\phi_{i+1}(k,p,i)$ for all $p \ge i+1$.

\begin{corollary}\label{cor:asymptotic}
Fix $i$ and $p\ge i+1$.  If
$\phi_{i+1}(k,i+1,i)
 \le
 \left(1+o(1)\right)\binom{k+i}{2i+1}$,
then $\phi_{i+1}(k,p,i)
 \le
 \left(1+o(1)\right)\binom{k+i}{p+i}$.
\end{corollary}

\smallskip

We continue with the reduction in the unrestricted case. Our proof works only in the case $i=1$ here.

\begin{lemma}
\label{lem:reduction_unrestricted}
Suppose that \(\phi(k,2,1)\le\binom{k+1}{3}\) for every \(k\ge2\). Then \(\phi(k,p,1)\le\binom{k+1}{p+1}\) for every \(k\ge p\ge2\).
\end{lemma}

\begin{proof}
    We start by an important observation.
\begin{claim} \label{p-c le1}
    For any $k$-uniform $\mathcal{F} \subset \binom{[n]}{k}$ that maximizes $\phi(\F,p,1)$, there exists $\mathcal{F}_0 \subset \mathcal{F}$ with $\tau(\mathcal{F}_0) = 1$ such that any $G \in \C_{p,1}(\mathcal{F})$ is still a minimal $p$-cover of $\mathcal{F}_0$.
\end{claim}
\begin{proof}
    If $\tau(\mathcal{F}) = 1$, then we are done. Otherwise, if possible, we delete some $F \in \mathcal{F}$ such that any $G \in \C_{p,1}(\mathcal{F})$ is still a  minimal $p$-cover of $\mathcal{F} \backslash  \{F\} $. We repeat this operation until $\mathcal{F}$ is minimal to $\C_{p,1}(\mathcal{F})$ i.e. for any $F' \in \mathcal{F}$, there exists some $G \in \C_{p,1}(\mathcal{F})$ such that $G$ is not a minimal $p$-cover of $\mathcal{F} \backslash \{F'\}$. We denote the new $\mathcal{F}$ as $\mathcal{F}_0$. By definition, $\C_{p,1}(\F_0)\supseteq \C_{p,1}(\F)$, and extremality of the original family implies $\C_{p,1}(\F_0)= \C_{p,1}(\F)$.
    
    For a set $F_0 = \{a_1,...,a_k\} \in \mathcal{F}_0$, denote $G_0 = \{g_1,...,g_{p+1} \} \in \C_{p,1}(\mathcal{F})$ the set that is not a minimal $p$-cover of $\mathcal{F}_0 \backslash \{F_0\}$. As $G_0\in \C_{p,1}(\F)$, $G_0$ is a $p$-cover of $\mathcal{F}_0 \backslash \{F_0\}$. Since $G_0$ is not a minimal $p$-cover of $\mathcal{F}_0 \backslash \{F_0\}$, there exists a $g_i \in G_0$ such that all $F \in \mathcal{F}_0 \backslash \{F_0\}$ contain $G_0 \backslash \{g_i\}$. As $p\ge 2$, we obtain $|F_0 \cap ( G_0 \backslash \{g_i \})|=p- 1\ge 1$. In particular, $F_0 \cap ( G_0 \backslash \{g_i \})\ne \emptyset$. Therefore all $F \in \mathcal{F}_0$ contain the non-empty $F_0\cap (G_0 \backslash \{g_i\})$ thus  $\tau(\mathcal{F}_0) = 1$.
\end{proof}

We use induction on $k$ and $p$. For the case $k = p$, it is easy to check that $\phi(p,p,1) = \binom{p+1}{p+1} = 1$. Indeed, for a $p$-uniform family $\F$, and $G\in \C_{p,1}(\F)$ (and in general, any $p$-cover) should contain all $F\in \F$. As the union of two $p$-sets has size at least $p+1$, there can be at most one minimal $p$-cover of size $p+1$. Also, the assumption of the lemma gives the base case $p=2$ for arbitrary $k$.

Now we suppose that $p >2$ and $k > p$. For any $k$-uniform $\mathcal{F}$ that maximizes $\phi(\F,p,1)$, by Claim \ref{p-c le1}, we can obtain a subfamily $\mathcal{F}_0 \subset \mathcal{F}$ such that $\bigcap_{F\in  \mathcal{F}_0}F \ne \emptyset$ and any $G \in \C_{p,1}(\mathcal{F})=:\G$ is still a minimal $p$-cover of $\mathcal{F}_0$. By symmetry, we can assume $1 \in \bigcap_{F\in  \mathcal{F}_0}F$. We make two observations:
\begin{itemize}
    \item 
    Any $G' \in \mathcal{G}(1)=\{G\setminus \{1\}:1 \in G\in \G\}$ is a minimal $(p-1)$-cover of size $p$ of $\mathcal{F}_0(1)=\{F\setminus \{1\}:F\in \F_0,1\in F\}=\{F\setminus \{1\}:F\in \F_0\}$. Indeed, for any $F\in \F_0$, we have $|(G\setminus \{1\})\cap (F\setminus \{1\})|=|G\cap F|-1\ge p-1$. Also, by minimality of $G$, for any $x\in G\setminus \{1\}$ there exists $F_x\in \F_0$ with $|(G\setminus \{x\})\cap F_x|=p-1$ and so $|(G\setminus \{1,x\}\cap (F_x\setminus \{1,x\})|=p-2$. As all sets of $\F_0$ contain $1$, $F_x\setminus \{1\}$ belongs to $\F_0(1)$.
    \item 
    Any $G'' \in \mathcal{G}(\bar{1})=\{G\in \G:1\notin G\}$ is a minimal $p$-cover of size $p+1$ of $\mathcal{F}_0(1)$. Indeed, as $1\notin G''$, $|G''\cap F\setminus \{1\}|=|G''\cap F|\ge p$ for all $F\in \F_0(1)$ and minimality follows as for the previous observation.
\end{itemize} 
As $\F_0(1)$ is $(k-1)$-uniform, by induction, we obtain $|\mathcal{G}(1)| \le \binom{(k-1)+1}{(p-1)+1}=\binom{k}{p}, ~ |\mathcal{G}(\bar{1})| \le\binom{(k-1)+1}{p+1}= \binom{k}{p+1}$ and thus $|\mathcal{G}| = |\mathcal{G}(1)|+|\mathcal{G}(\bar{1})| \le \binom{k+1}{p+1}$.
\end{proof}

\medskip

In light of Lemma \ref{lem:reduction_unrestricted}, we direct our attention to the case $p=2,~i=1$. We will need the following lemma.

\begin{lemma}\label{graphlemma}
Let $H$ be a graph with vertex set $A$, where $|A|=m$.
For each $x\in A$, let $J_x\subseteq A$ be an independent set
of $H$ containing $x$.
Let $e(H)$ and $t(H)$ denote the numbers of edges and triangles
of $H$, respectively.
Then, for every integer $s\ge0$,
\[
t(H)+se(H)
+\sum_{x\in A}|J_x|
 \left(s+\frac{d_H(x)}2\right)
\le \binom{m+s+1}{3}.
\]
\end{lemma}

\begin{proof}
Write $c_x=|J_x|$ and
\[
L_s(H,\{J_x\})
:=t(H)+se(H)
+\sum_{x\in A}c_x\left(s+\frac{d_H(x)}2\right).
\]
We proceed by induction on $m$, with $s$ fixed.
For $m=0$, the left-hand side is zero, so the assertion holds.

Suppose $m\ge1$, and choose any $v\in A$.
Put
\[
H'=H-v,\qquad
J'_x=J_x\setminus\{v\}\quad(x\in A\setminus\{v\}).
\]
Each $J'_x$ is an independent set of $H'$ containing $x$.
Thus, by induction,
\[
L_s(H',\{J'_x\})\le\binom{m+s}{3}.
\]

We will prove that
\begin{equation}\label{eq:graph-deletion-bound}
L_s(H,\{J_x\})-L_s(H',\{J'_x\})
\le\binom{m+s}{2}.
\end{equation}
Let
\[
N=N_H(v),\qquad d=|N|,\qquad
Q=\{x\in A\setminus\{v\}:v\in J_x\}.
\]
Since $J_x$ is independent and contains $x$, we have
$Q\cap N=\varnothing$.
Moreover,
\[
|J'_x|=c_x-\mathbf{1}_{\{x\in Q\}},
\qquad
d_{H'}(x)=d_H(x)-\mathbf{1}_{\{x\in N\}}.
\]
Consequently,
\begin{align*}
\Delta
&:=L_s(H,\{J_x\})-L_s(H',\{J'_x\})\\
&=e_H(N)+sd+s(c_v+|Q|)
  +\frac12c_vd
  +\frac12\sum_{x\in N}c_x
  +\frac12\sum_{x\in Q}d_H(x),
\end{align*}
where $e_H(N)$ is the number of edges of $H[N]$.

Let $S$ be a new $s$-element set, let $\infty$ be a further
new point, and put
\[
Y=(A\setminus\{v\})\cup S\cup\{\infty\}.
\]
Thus $|Y|=m+s$.
We assign the terms of $\Delta$ as weights to pairs in
$\binom Y2$, ensuring that each pair receives weight at most $1$.

Put
\[
U=J_v\setminus\{v\},\qquad M=U\cap Q.
\]
Both $U$ and $Q$ are disjoint from $N$.
Make the following assignments.
\begin{enumerate}
\item
Each edge of $H[N]$ contributes weight $1$ to itself.
The total contribution is $e_H(N)$.

\item
For every $x\in N$ and $\rho\in S$, place weight $1$
on $\{x,\rho\}$.
The total contribution is $sd$.

\item
For every $y\in J_v$ and $\rho\in S$, place weight $1$
on $\{y,\rho\}$ if $y\ne v$, and on $\{\infty,\rho\}$
if $y=v$.
The total contribution is $sc_v$.

\item
For every $x\in Q\setminus M$ and $\rho\in S$, place weight $1$
on $\{x,\rho\}$.
For each $x\in M$ and $\rho\in S$, defer the corresponding
unit of weight.
The assigned and deferred weights together total $s|Q|$.

\item
For every $x\in N$ and $y\in J_v$, place weight $1/2$
on $\{x,y\}$ if $y\ne v$, and on $\{x,\infty\}$ if $y=v$.
The total contribution is $\frac12c_vd$.

\item
For every $x\in N$ and $y\in J_x$, place weight $1/2$
on $\{x,y\}$ if $y\ne x$, and on $\{x,\infty\}$ if $y=x$.
These pairs are well defined because $v\notin J_x$ for $x\in N$.
The total contribution is $\frac12\sum_{x\in N}c_x$.

\item
For every $x\in Q$ and $y\in N_H(x)$, place weight $1/2$
on $\{x,y\}$.
The total contribution is $\frac12\sum_{x\in Q}d_H(x)$.
\end{enumerate}

We first check that these assignments, excluding the deferred
weights, give every pair weight at most $1$.
Put
\[
W=A\setminus(N\cup\{v\}),
\]
so $U,Q\subseteq W$.

Pairs joining $S$ to $A\setminus\{v\}$ receive weight at most $1$:
the only possible overlap is between steps~3 and~4 at vertices
of $M$, and those weights from step~4 were deferred.
Each pair $\{\infty,\rho\}$ with $\rho\in S$ receives weight $1$
from step~3.
Each pair $\{x,\infty\}$ with $x\in N$ receives weight $1/2$
from each of steps~5 and~6, and such pairs with $x\in W$
receive no weight.

An edge inside $N$ receives only its weight from step~1.
A non-edge inside $N$ receives at most two half-weights
from step~6.
A pair joining $x\in N$ to $y\in W$ receives at most one
half-weight from step~5 and at most one half-weight altogether
from steps~6 and~7.
Indeed, step~6 requires $y\in J_x$, and hence $xy\notin E(H)$,
whereas step~7 requires $xy\in E(H)$.
Finally, a pair inside $W$ receives at most two half-weights
from step~7.
Pairs inside $S$ receive no weight.
This proves the required capacity bound before assigning
the deferred weights.

There are $s|M|$ deferred units.
The following pairs are all unused:
\[
\bigl\{\{x,\infty\}:x\in M\bigr\}
\;\cup\;
\binom U2
\;\cup\;
\binom S2.
\]
Indeed, $M\subseteq W$.
Also, pairs inside $U$ have both endpoints in $W$, excluding
steps~1, 5, and~6, while the independence of $U$ excludes
step~7.

Write $a=|U|=c_v-1$ and $b=|M|\le a$.
The number of unused pairs displayed above is
\[
b+\binom a2+\binom s2.
\]
If $s=0$, there are no deferred weights.
If $s\ge1$, then
\begin{align*}
b+\binom a2+\binom s2-sb
&=\binom a2+\binom s2-(s-1)b\\
&\ge \binom a2+\binom s2-(s-1)a\\
&=\frac{(a-s)(a-s+1)}2
\ge0,
\end{align*}
where the last inequality follows because $a-s$ is an integer.
Thus the deferred units can be assigned to distinct unused pairs.

All terms of $\Delta$ have now been assigned, and every pair
of $Y$ receives weight at most $1$.
Therefore
\[
\Delta\le\binom{|Y|}{2}=\binom{m+s}{2},
\]
proving \eqref{eq:graph-deletion-bound}.
Combining this with the induction hypothesis yields
\[
L_s(H,\{J_x\})
=L_s(H',\{J'_x\})+\Delta
\le\binom{m+s}{3}+\binom{m+s}{2}
=\binom{m+s+1}{3}.
\]
\end{proof}

\begin{lemma}\label{graphlemma-equality}
Let $m\ge2$.
Under the assumptions of Lemma~\ref{graphlemma},
\[
t(H)+\frac12\sum_{x\in A}|J_x|d_H(x)
=\binom{m+1}{3}
\]
if and only if $H$ is complete and $J_x=\{x\}$ for every
$x\in A$.
\end{lemma}

\begin{proof}
For brevity, write
\[
L_0(H,\{J_x\})
=t(H)+\frac12\sum_{x\in A}|J_x|d_H(x).
\]
If $H=K_m$, independence and $x\in J_x$ imply $J_x=\{x\}$
for every $x\in A$.
Consequently,
\[
L_0(H,\{J_x\})
=\binom m3+\frac12m(m-1)
=\binom{m+1}{3}.
\]

For the converse, we proceed by induction on $m$.
When $m=2$, an edgeless graph gives $L_0(H,\{J_x\})=0$,
whereas $K_2$ gives $L_0(H,\{J_x\})=1$.
Thus the assertion holds for $m=2$.

Suppose $m\ge3$ and
\[
L_0(H,\{J_x\})=\binom{m+1}{3}.
\]
Choose any $v\in A$, and put
\[
H'=H-v,\qquad
J'_x=J_x\setminus\{v\}\quad(x\ne v).
\]
Lemma~\ref{graphlemma}, applied to $H'$ with $s=0$, gives
\[
L_0(H',\{J'_x\})\le\binom m3.
\]
The deletion estimate
\eqref{eq:graph-deletion-bound}, also with $s=0$, gives
\[
L_0(H,\{J_x\})-L_0(H',\{J'_x\})\le\binom m2.
\]
Since
\[
\binom{m+1}{3}=\binom m3+\binom m2,
\]
equality must hold in both inequalities.
In particular,
\[
L_0(H',\{J'_x\})=\binom m3.
\]
By the induction hypothesis, $H-v$ is complete.

The vertex $v$ was arbitrary.
For any two distinct vertices $x,y\in A$, choose
$v\in A\setminus\{x,y\}$.
Since $H-v$ is complete, $xy\in E(H)$.
Thus $H$ is complete.
Finally, independence and $x\in J_x$ force $J_x=\{x\}$
for every $x\in A$.
\end{proof}

\begin{theorem}\label{k21}
Let $k \ge 3$ and $n \ge k+1$. Then 
\[
\phi(k,2,1)=\phi_2(k,2,1)=\binom{k+1}{3}.
\]
Furthermore, if $\phi(\F,2,1)=\binom{k+1}{3}$ for some $k$-uniform $\F$ with $\tau(\F)=2$, then $\F=\binom{X}{k}$ for some $(k+1)$-set $X$.
\end{theorem}

\begin{proof}
Let $\mathcal F \subset \binom{[n]}{k}$. 
We can assume  $\mathcal F \ne \emptyset$, and define
$I = \bigcap_{F \in \mathcal F} F, ~r = |I|$.
We write each $F \in \mathcal F$ as
$F = I \cup F'$,
where $F' \subset [n] \setminus I, ~|F'| = k - r$.
Set $\mathcal F' = \{ F \setminus I : F \in \mathcal F \}$.
Then $\mathcal F' \subset \binom{[n]\setminus I}{k-r}$ 
and $\bigcap_{F' \in \mathcal F'} F' = \emptyset$. Note that $r<k$, as otherwise $\F$ consists of only one set and has no minimal $2$-covers of size larger than $2$.

Let $T$ be a triple. By definition, it is a $(2,1)$-cover if
$|T \cap F| \ge 2$ for all $F \in \mathcal F$. Let $P \subset T$, $|P| = 2$. Then
$|P \cap F| = 2$ for all $F \in \mathcal F$
if and only if
$P \subset I$.
Hence $T$ is minimal if and only if no two-element subset of $T$ is contained
in $I$. Equivalently,
$|T \cap I| \le 1$.

\bigskip

Define a graph $G$ on $U = [n] \setminus I$. For distinct
$x, y \in U$, let
$xy \in E(G)$
if and only if
$\{x, y\}$ is a cover of $\F'$.
Two facts follow.
First, if $T \subset U$ and $|T| = 3$, then
$T$ is a  $(2,1)$-cover
if and only if $T$ is a triangle in $G$. Indeed, for every $F' \in \mathcal F'$,
$|T \cap F'| \ge 2$
if and only if no two points of $T$ can simultaneously avoid $F'$, i.e.,
every two-element subset of $T$ meets every $F'$. This is exactly
the condition that all three edges of $T$ belong to $G$.

Second, if $i \in I$ and $x, y \in U$, then
$\{i, x, y\}$
is a minimal $(2,1)$-cover if and only if $xy \in E(G)$. This follows from
$|\{i, x, y\} \cap F| = 1 + |\{x, y\} \cap F'|$,
so the cover condition is equivalent to $\{x, y\}$ meeting all
$F'$, i.e., $xy \in E(G)$; minimality is already guaranteed by
$|T \cap I| \le 1$.

Therefore, if $e(G)$ denotes the number of edges and $t(G)$ the
number of triangles of $G$, then
\[
\phi(\F,2,1) = t(G) + r e(G).
\]
Thus it remains to prove
$t(G) + r e(G) \le \binom{k+1}{3}$.

Choose any
$A \in \mathcal F'$.
Since $|A| = k-r$ and $A$ is a vertex cover of $G$, the set $B = U \setminus A$
is independent in $G$.
Let $H = G[A]$.
For $x \in A$, define
$b_x = |N_G(x) \cap B|$.
Then $e(G) = e(H) + \sum_{x \in A} b_x$.

The triangles of $G$ fall into two classes: those entirely in $A$, of which there are $t(H)$ and those containing a point of $B$. For $z \in B$, let
$S_z = N_G(z) \cap A$.
Then the number of triangles containing $z$ is $e_H(S_z)$.
Hence
\[
t(G) = t(H) + \sum_{z \in B} e_H(S_z).
\]

Now
\[
\sum_{z \in B} e_H(S_z)
\le
\frac12 \sum_{x \in A} b_x d_H(x),
\]
because for each $z \in B$,
$e_H(S_z)
=
\frac12 \sum_{x \in S_z} d_{H[S_z]}(x)$,
and $d_{H[S_z]}(x) \le d_H(x)$.
Therefore
\[
t(G) + r e(G)
=
t(H) + \sum_{z \in B} e_H(S_z)
+ r e(H) + r \sum_{x \in A} b_x \le
t(H) + r e(H)
+ \sum_{x \in A} b_x \left( r + \frac{d_H(x)}{2} \right).
\]

It remains to bound $b_x$ in terms of the independent sets
available in the lemma.

Since $\bigcap_{F' \in \mathcal F'} F' = \emptyset$,
for each $x \in A$, there exists $F_x' \in \mathcal F'$ such that $x \notin F_x'$.
Because $F_x'$ is a vertex cover of $G$ and $x \notin F_x'$,
every neighbour of $x$ in $B$ must belong to $F_x'$; otherwise,
if $z \in B$, $xz \in E(G)$, and $z \notin F_x'$, then the edge
$xz$ has neither endpoint in $F_x'$, contradicting that $F_x'$
is a vertex cover.
Thus
$N_G(x) \cap B \subset F_x' \cap B$, and 
so $b_x \le |F_x' \cap B|$.
On the other hand, since $|F_x'| = |A| = k-r$,
\[
|A \setminus F_x'| = |F_x' \setminus A| = |F_x' \cap B|.
\]
Define $J_x = A \setminus F_x'$.
Then $x \in J_x$,
and $J_x$ is an independent set in $H$, because
$J_x \subset U \setminus F_x'$, and $U \setminus F_x'$ is
independent in $G$. Moreover,
$|J_x| = |F_x' \cap B| \ge b_x$.

Apply Lemma \ref{graphlemma} to $H$ and the independent sets $J_x$ with $s=r$:
\[
t(H) + r e(H)
+ \sum_{x \in A} |J_x|
\left( r + \frac{d_H(x)}{2} \right)
\le
\binom{(k-r)+r+1}{3}.
\]
Since $|J_x| \ge b_x$ and $r + d_H(x)/2 \ge 0$, we get
\[
\phi(\F,2,1)=t(G)+re(G)\le t(H) + r e(H)
+ \sum_{x \in A} b_x
\left( r + \frac{d_H(x)}{2} \right)
\le
\binom{k+1}{3}.
\]

Suppose now that $\tau(\F)=2$ and equality holds. Then $I=\emptyset$, so $r=0$ and $|A|=k$. Equality must hold throughout the preceding chain of inequalities. In particular, equality holds in Lemma~\ref{graphlemma} with $s=0$. Lemma~\ref{graphlemma-equality} therefore gives $H=K_k$ and $J_x=\{x\}$ for every $x\in A$.
Since $d_H(x)=k-1>0$, equality in the replacement of $b_x$ by $|J_x|$ yields $b_x=|J_x|=1$ for every $x\in A$.
Equality also holds in
\[
\sum_{z\in B}e_H(S_z)
\le \frac12\sum_{x\in A}b_xd_H(x).
\]
Consequently, whenever $x\in S_z$, we have
$d_{H[S_z]}(x)=d_H(x)=k-1$. As $H=K_k$, every nonempty $S_z$ is therefore equal to $A$. Since $b_x=1$ for every $x\in A$, there is exactly one point $z\in B$ for which $S_z=A$, and all other points of $B$ are isolated in $G$. Thus, with $X=A\cup\{z\}$, $G$ is $K_X$ and some isolated vertices with $|X|=k+1$.

Every $F\in\F$ is a $k$-element vertex cover of $G$, since the complement of $F$ is independent in $G$. It follows that $F=X\setminus\{x\}$ for some $x\in X$. Finally, $\bigcap_{F\in\F}F=\emptyset$, and hence every point of $X$ is omitted by some member of $\F$. Therefore
$\F=\binom{X}{k}$.
The converse is immediate from the construction in Section~2.
\end{proof}

\begin{proof}[Proof of Theorem \ref{thm:main}]
The equality of the two extremal quantities follows from Theorem~\ref{k21}, Lemma~\ref{lem:reduction_unrestricted}, and the construction $\binom{X}{k}$ on a $(k+1)$-set $X$.

It remains to prove uniqueness under the assumption $\tau(\F)=2$. For $p=2$, this was proved in Theorem~\ref{k21}. Let $3\le p<k$ and suppose
$|\C_{p,1}(\F)|=\binom{k+1}{p+1}$.
For every $q$ with $3\le q\le p$, we have
$\partial_q\C_{q,1}(\F)\subseteq\C_{q-1,1}(\F)$ and 
$|\C_{q-1,1}(\F)|\le\binom{k+1}{q}$.
Starting with $q=p$ and applying the equality statement in Lemma~\ref{lem:clique-KK} successively, we obtain
$|\C_{q-1,1}(\F)|=\binom{k+1}{q}$
at every step. In particular,
$|\C_{2,1}(\F)|=\binom{k+1}{3}$.
Since $\tau(\F)=2$, the uniqueness statement in Theorem~\ref{k21} now implies that
$\F=\binom{X}{k}$
for some $(k+1)$-set $X$. Conversely, this family has all members of $\binom{X}{p+1}$ as its minimal $(p,1)$-covers and is therefore extremal.

Finally, for \(p=k\), a \(k\)-cover contains \(\bigcup\mathcal G\). Hence
\(
\phi(\mathcal G,k,1)=1\) if and only if \(
\left|\bigcup\mathcal G\right|=k+1.
\)
If additionally \(\tau(\mathcal G)\ge2\), its common intersection is empty. A family of \(k\)-subsets of a fixed \((k+1)\)-set has empty intersection only when it contains all \(k+1\) possible members. This establishes the required uniqueness at \(p=k\). Add this observation before invoking the corollary.
\end{proof}

\section{Determining $\phi(k,2,2)$}

The aim of this section is to prove Theorem \ref{thm:k22} that we recall here.

\thmktwotwo*

\begin{proof}
  We proceed by induction on $k$.
  The assertion is immediate for $k=1$.

  Fix a $k$-uniform family $\F$, and let $\C$ be the family of its
  minimal $2$-covers of size $4$. If $C\in\C$, then every three-element
  subset of $C$ is an ordinary transversal of $\F$: an edge avoiding
  such a triple could meet $C$ in at most the one remaining point.
  Consequently,  $\C\ne\emptyset$ implies $\tau(\F)\le 3$.
  We consider the three possible positive values of $\tau(\F)$.

  \medskip
  \noindent
  \textbf{Case 1: $\tau(\F)=1$.}
  Let $a$ be a point common to every member of $\F$, and
  define the $(k-1)$-uniform family  $\G=\{F\setminus\{a\}:F\in\F\}$.
  The covers in $\C$ that avoid $a$ are precisely minimal
  four-element $2$-covers of $\G$, and hence, by induction, there are at most $\binom{k-1}{2}^2$
  of them.

  Now let $C=\{a\}\cup T\in\C$, where $|T|=3$.  The set $T$ is an
  ordinary transversal of $\G$.  Moreover, for every $t\in T$,
  minimality of $C$ supplies an edge $F\in\F$ such that
  \[
    \bigl|F\cap(\{a\}\cup(T\setminus\{t\}))\bigr|\le 1.
  \]
  As $a\in F$, the edge $F\setminus\{a\}$ avoids $T\setminus\{t\}$.
  Thus $T$ is a minimal ordinary transversal of $\G$.  By Proposition \ref{trivialbound} applied with $p=1,i=2$,
  the number of choices for $T$ is at most $(k-1)^3$, and therefore $|\C|\le \binom{k-1}{2}^2+(k-1)^3=\binom{k}{2}^2$ as claimed by the theorem.

  \medskip
  \noindent
  \textbf{Case 2: $\tau(\F)=2$.}
  Fix a minimum transversal $P=\{a,b\}$.  Since neither singleton is a
  transversal, there are edges $A,B\in\F$ such that  $a\in A, b\notin A, b\in B, a\notin B$.
  Partition $\C$ according to the size of
  the intersection with $P$.

  First consider covers $C$ avoiding $P$.  For every $F\in\F$, form a
  $(k-1)$-element set
  \[
    G_F=
    \begin{cases}
      F\setminus P,
        & |F\cap P|=1,\\[2mm]
      (F\setminus P)\cup\{z_F\},
        & |F\cap P|=2,
    \end{cases}
    \]
  where the $z_F$ are new private points, distinct from the original
  ground set and from one another.  This is well defined because $P$
  meets every edge.  Let $\G=\{G_F:F\in\F\}$.  As $C$ uses neither a
  point of $P$ nor a new point, then for every $C'\subseteq C$ and
  every $F\in\F$ we have $|C'\cap F|=|C'\cap G_F|$.
  Hence every member of $\C$ avoiding $P$ remains a minimal
  four-element $2$-cover of the $(k-1)$-uniform family $\G$ and thus by induction there are at
  most $\binom{k-1}{2}^2$ such covers.

  Next consider covers containing $P$, i.e. $C=P\cup Q\in\C$, where $|Q|=2$.  Define  $\cH_P
      =\{F\setminus P:F\in\F,\ |F\cap P|=1\}$.
  This is a $(k-1)$-uniform family.  The $2$-cover condition implies that
  $Q$ is an ordinary transversal of $\cH_P$.  For each $q\in Q$,
  minimality of $C$ supplies an edge $F$ satisfying
  \[
    |F\cap(P\cup(Q\setminus\{q\}))|\le 1.
  \]
  Since $P$ is a transversal, this edge meets $P$ exactly once and
  avoids $Q\setminus\{q\}$.  Thus $Q$ is a minimal ordinary
  transversal of $\cH_P$.   By Proposition \ref{trivialbound} applied with $p=i=1$, the number of covers in
  this class is at most $(k-1)^2$.

  It remains to count covers meeting $P$ once.  Consider first a cover
  of the form  $C=\{a\}\cup T,
     b\notin T,
    |T|=3$.
  As $a\notin B$ and $C$ is a 2-cover of $\F$,
  \[
    |T\cap(B\setminus\{b\})|\ge2.
  \]
  Fix $Q\in\binom{B\setminus\{b\}}{2}$.  If $\{a\} \cup Q\cup\{x\}$ is a member of $\C$, then
  minimality says that $\{a\}\cup Q$ is not a $2$-cover.  Choose
  $H_Q\in\F$ with $|H_Q\cap (\{a\}\cup Q)|\le 1$.
  Since $\{a\}\cup Q\cup\{x\}$ is a $2$-cover, it follows that $|H_Q\cap (\{a\}\cup Q)|=1$ and  $x\in H_Q\setminus (\{a\}\cup Q)$.
  Therefore a fixed $Q$ has at most $k-1$ possible completion
  points $x$.  Every cover under consideration contains at least one
  pair $Q$ in $B\setminus \{b\}$, so the number of covers containing $a$ but not
  $b$ is at most  $(k-1)\binom{k-1}{2}$.

  The same argument with $a$ and $b$ interchanged gives the same bound
  for covers containing $b$ but not $a$.  Thus the total contribution
  from covers meeting $P$ once is at most $2(k-1)\binom{k-1}{2}=(k-1)^2(k-2)$.
 So the total number of 2-covers in $\C$ is at most $\binom{k-1}{2}^2+(k-1)^2(k-2)+(k-1)^2=\binom{k-1}{2}^2+(k-1)^3=\binom{k}{2}^2$ as claimed.

  \medskip
  \noindent
  \textbf{Case 3: $\tau(\F)=3$.}
  Fix an edge $A\in\F$. By $\tau(\F)=3$, no pair $P\in\binom{A}{2}$ is an ordinary
  transversal, so for each such $P$ choose an edge $F_P\in\F$
  disjoint from $P$.  Let $d(P)$ be the number of members of $\C$
  containing $P$.  If $C=P\cup Q\in\C$, then $F_P\cap P$ is empty,
  and the $2$-cover condition forces both points of $Q$ to belong to
  $F_P$.  Consequently, $d(P)\le\binom{k}{2}$.
  Every $C\in\C$ has at least two points in $A$.  Double-counting
  pairs $(C,P)$ with $P\in\binom{C\cap A}{2}$
  gives
  \[
    |\C|
      \le \sum_{C\in\C}\binom{|C\cap A|}{2}
      = \sum_{P\in\binom{A}{2}}d(P)
      \le \binom{k}{2}^{\!2}.  
  \]

  For equality, take two disjoint $k$-element sets $A$ and $B$ and let
  $\F=\{A,B\}$.  Its minimal $2$-covers of size $4$ are exactly the
  sets containing two points of $A$ and two points of $B$.  Their
  number is  $\binom{k}{2}^{\!2}$.
\end{proof}

\section{Cross-$p$-intersecting families}

The main goal of this section is to prove Theorem \ref{crosspintersecting} that we restate here for convenience. Recall that for any family $\G$ of sets we defined $\mathcal F_{\mathcal G,n,\ell,p}
 =
 \left\{F\in\binom{[n]}{\ell}:
 |F\cap G|\ge p\text{ for every }G\in\mathcal G\right\}$. 

 \crosspintersecting*

\begin{proof}
By definition, $\phi_q(k,p,q-1)
 = \max_{\tau(\mathcal G)\ge q}\phi(\mathcal G,p,q-1)$.

We use the following elementary counting observation.  Uniformly over all
\(k\)-uniform families \(\mathcal G\) satisfying \(\tau(\mathcal G)\ge q\),
\begin{equation}\label{eq:cover-count}
 |\mathcal F_{\mathcal G,n,\ell,p}|
 =
 \phi(\mathcal G,p,q-1)\binom{n-p-q+1}{\ell-p-q+1}
 +O\bigl(n^{\ell-p-q}\bigr).
\end{equation}

Indeed, every member of \(\mathcal F_{\mathcal G,n,\ell,p}\) contains an
inclusion-minimal \(p\)-cover \(T\) of \(\mathcal G\).  If \(P\subseteq T\)
has size \(p-1\), then \(T\setminus P\) meets every member of \(\mathcal G\).
Consequently, $q\le \tau(\mathcal G)\le |T|-p+1$,
and hence \(|T|\ge p+q-1\).

For each fixed \(r\le \ell\), the number of inclusion-minimal \(p\)-covers
of size \(r\) is bounded by a constant depending only on \(k,p,r\).  This
follows from the usual branching argument: starting with a partial cover
\(X\), if \(X\) is not a \(p\)-cover, choose \(G\in\mathcal G\) with
\(|G\cap X|<p\); every extension of \(X\) to a \(p\)-cover must add at
least \(p-|G\cap X|\) elements of the \(k\)-set \(G\).  Branching over
these choices gives a bounded-depth tree with bounded branching number.

It follows that minimal covers of size at least $p+q$ contribute only
\(O(n^{\ell-p-q})\) members of
\(\mathcal F_{\mathcal G,n,\ell,p}\).  Each \(T\in\mathcal C_{p,q-1}(\mathcal G)\)
is contained in exactly $\binom{n-p-q+1}{\ell-p-q+1}$
members of \(\binom{[n]}{\ell}\), while the families arising from two
distinct such \(T\)'s overlap in only \(O(n^{\ell-p-q})\) sets.  This
proves \eqref{eq:cover-count}.

Now let \((\mathcal F,\mathcal G)\) be cross-\(p\)-intersecting with
\(\tau(\mathcal G)\ge q\).  Necessarily
\(\mathcal F\subseteq\mathcal F_{\mathcal G,n,\ell,p}\), and therefore
\[
|\mathcal F|+|\mathcal G|
\le
\phi(\mathcal G,p,q-1)\binom{n-p-q+1}{\ell-p-q+1}
 +O\bigl(n^{\ell-p-q}\bigr)+O(n^k)\le
\phi_q(k,p,q-1)\binom{n-p-q+1}{\ell-p-q+1}
 +O\bigl(n^{\ell-p-q}\bigr).
\]
Here we used $\ell-p-q+1\ge k+1$, so that \(n^k=O(n^{\ell-p-q})\).

Conversely, choose a \(k\)-uniform family \(\mathcal G_0\) with
\(\tau(\mathcal G_0)\ge q\) and
$\phi(\mathcal G_0,p,q-1)=\phi_q(k,p,q-1)$.
Then
\((\mathcal F_{\mathcal G_0,n,\ell,p},\mathcal G_0)\) is
cross-\(p\)-intersecting, and \eqref{eq:cover-count} gives
\[
|\mathcal F_{\mathcal G_0,n,\ell,p}|+|\mathcal G_0|
 =
\bigl(\phi_q(k,p,q-1)+o(1)\bigr)
\binom{n-p-q+1}{\ell-p-q+1}.
\]
This proves the asymptotic assertion.

Finally, suppose that, up to isomorphism, there is a unique \(k\)-uniform
family \(\mathcal G_0\) attaining
\(\phi_q(k,p,q-1)\).  If
\(\phi(\mathcal G,p,q-1)\le\phi_q(k,p,q-1)-1\), then \eqref{eq:cover-count}
shows that
\begin{align*}
|\mathcal F_{\mathcal G_0,n,\ell,p}|+|\mathcal G_0|
-
\bigl(|\mathcal F_{\mathcal G,n,\ell,p}|+|\mathcal G|\bigr)
 & = 
(\phi_q(k,p,q-1)-\phi(\G,p,q-1))\binom{n-p-q+1}{\ell-p-q+1}
 +O(n^{\ell-p-q})\\
 & \ge  \binom{n-p-q+1}{\ell-p-q+1}
 +O(n^{\ell-p-q}) >0    
\end{align*}
for all sufficiently large \(n\).  Hence every extremal pair must have
\(\phi(\mathcal G,p,q-1)=\phi_q(k,p,q-1)\), and therefore
\(\mathcal G\) is isomorphic to \(\mathcal G_0\).  For this fixed
\(\mathcal G\), the largest possible cross-\(p\)-intersecting family is
precisely \(\mathcal F_{\mathcal G,n,\ell,p}\).  Consequently,
\[
m(n,\ell,k,p,q)
 =
|\mathcal F_{\mathcal G_0,n,\ell,p}|+|\mathcal G_0|
\]
for all sufficiently large \(n\).
\end{proof}

\section*{Acknowledgement}

The research of Yandong Bai and Haoyun Gu was supported by the National Natural Science Foundation of China (No. 12671426), the National Key Research and Development Program of China (No. 2026YFE0151700), and the Natural Science Basic Research Program of Shaanxi Province (No. 2026JC-YBMS0081). The research of Wenston J.T. Zang was supported by the National Natural Science Foundation of China (No. 12371336.)
Part of this work was done while Balázs Patkós was visiting Northwestern Polytechnical University.

\section*{Declaration on the use of AI}

The authors used ChatGPT 5.6 Sol to assist in finding and simplifying proofs and in preparing the manuscript. All arguments have been checked by the authors, who take full responsibility for the content.


\end{document}